\documentclass[11pt, reqno]{amsart}
\usepackage[utf8]{inputenc}
\usepackage{microtype}
\usepackage[english]{babel}
\usepackage{fullpage}
\usepackage{graphicx} % Required for inserting images

\usepackage{setspace}
\usepackage{amsmath}
\usepackage{amsthm}
\usepackage{amssymb}
\usepackage{amsfonts}
\usepackage{latexsym}
\usepackage{graphicx}
\usepackage{graphics}
\usepackage{epic}
\usepackage{eepic}
\usepackage{svg}
\usepackage{mathtools}
\usepackage{float}
\usepackage{blkarray}
\usepackage{nicematrix}
\usepackage{multirow}
\usepackage{esvect}
\usepackage{subcaption}
\usepackage[justification=centering]{caption}
\usepackage{sidecap}
\usepackage{hyperref}
\usepackage{wrapfig}
\usepackage{floatflt}

\theoremstyle{plain}
\newtheorem{theorem}{Theorem}
\numberwithin{theorem}{section}
\newtheorem{lemma}[theorem]{Lemma}
\newtheorem{proposition}[theorem]{Proposition}

\theoremstyle{definition}
\newtheorem{definition}[theorem]{Definition}
\newtheorem{example}[theorem]{Example}
\newtheorem{notation}[theorem]{Notation}
\newtheorem{question}[theorem]{Question}

\newtheorem{remark}[theorem]{Remark}

\newcommand{\Cc}{{\mathbb C}}

\newcommand{\Rr}{{\mathbb R}}

\newcommand{\Ff}{\mathcal F}

\newcommand{\pic}{\mathbf{P}}

\newcommand{\mTuple}{\mathbf{m}}
\newcommand{\RM}{\mathbf{R}}
\newcommand{\SR}{\mathbf{SR}}
\newcommand{\rank}{\text{rank }}
\newcommand{\pQ}{\mathbf{Q}}
\newcommand{\pS}{\mathbf{S}}

\newcommand{\eval}{{\big|}}

\title{Flexibility of Bar-and-Joint Frameworks via Slope Varieties}
\author{Yvan Grinspan}
\date{December 2026}

\begin{document}

\begin{abstract}
    Intuition tells us that triangles are rigid while quadrilaterals are not. More precisely, almost any realization of the $3$-cycle graph as a set of rigid bars in $\Rr^2$ attached at rotational joints, called a \textit{(bar-and-joint) framework}, is rigid, whereas almost every such realization of the $4$-cycle is flexible. A natural question arises from the qualifier ``almost" here: when does a framework realizing a \textit{generically rigid} graph, like the $3$-cycle, fail to be rigid? We extend a construction by Martin to describe these atypical frameworks using polynomial relations on edge slopes, which give significantly simpler results than existing approaches through edge lengths or vertex coordinates. Beyond making algebro-geometric computation tractable, slope coordinates also provide a method for decomposing framework flexibility conditions into simpler pieces using edge contraction.
\end{abstract}

\maketitle

\section{Introduction}\label{intro}

Classical combinatorial rigidity theory studies the flexibility and rigidity of \textit{bar-and-joint frameworks}, or configurations of fixed-length rods connected by rotational joints. A framework is said to be \textit{rigid} if, intuitively, it cannot be moved in any non-trivial way, i.e. aside from translation and rotation, while preserving edge lengths. Asimow and Roth show in \cite{asimow1978rigidity} that for a given graph $G$ and dimension $d$, either almost all frameworks on $G$ in $\Rr^d$ are rigid, or almost all frameworks on $G$ in $\Rr^d$ are flexible. We let $d = 2$ and focus on the former case, called a \textit{generically rigid} graph.

\begin{figure}[H]
    \centering
    \includegraphics[width=0.55\linewidth]{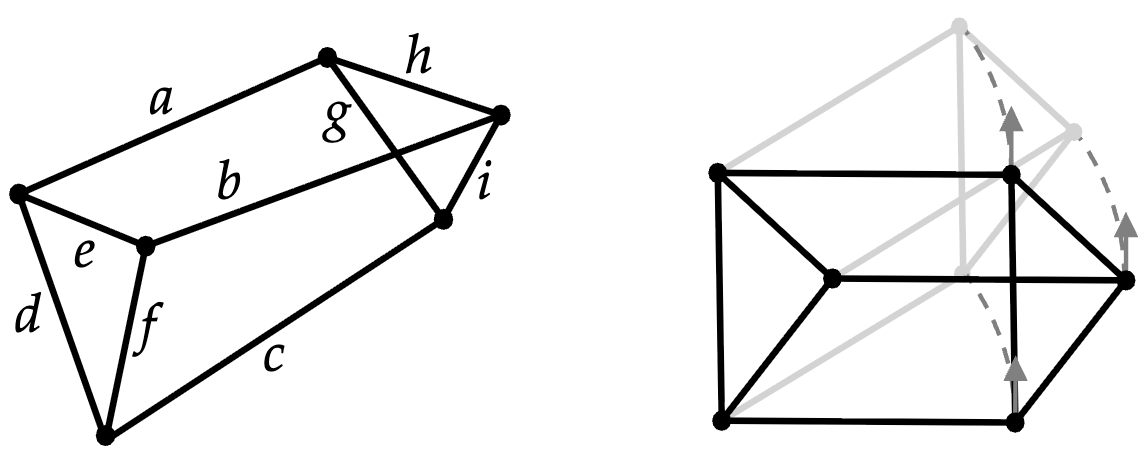}
    \captionsetup{width=0.8\textwidth}
    \caption{A rigid framework and a flexible framework arising from the same generically rigid graph. On the flexible framework, a set of vertex velocities and trajectories preserving all edge lengths is shown.}
    \label{fig:PrismGenAndFlex}
\end{figure}

As a motivating example of such a graph, consider the ``(triangular) prism," which we call $J$, and for which Figure \ref{fig:PrismGenAndFlex} shows two different frameworks.

\noindent If a framework on this graph consists of two congruent triangles connected by three parallel lines, like the one shown on the right, then it is flexible. More generally, letting the labels on the left represent variables for their respective edge slopes, we will show that frameworks that fail to be rigid lie in the union of three algebraic varieties:

\begin{itemize}
    \item $V_1 = V(\langle h - i, g - i \rangle)$
    \item $V_2 = V(\langle e - f, d - f \rangle)$
    \item $V_3 = V(\langle abg - bcg - ach +
     bch - bgh + cgh - abi + aci - agi + bgi + ahi - chi,\\
     abd - bcd - ace + bce - bde + cde - abf + acf - adf + bdf + aef - cef,\\ bceg - bdeg - bcfg + bdfg - bcdh + cdeh + bcfh - cefh + bdgh - cegh - bfgh + cfgh - dfgh + efgh + bcdi - bcei + bdei - cdei - bdfi + cefi - bdgi + degi + bfgi - efgi + cehi - dehi - cfhi + dfhi \rangle)$
\end{itemize}

The first two varieties have straightforward geometric interpretations. In $V_1$, the slopes $g$, $h$, and $i$ are all equal, meaning that the triangle on the right side of the graph has all three edges parallel and is thus degenerate. By the same reasoning, $V_2$ represents the case where the left triangle is degenerate. The meaning of $V_3$, however, is far less obvious, and since the flexible framework in Figure \ref{fig:PrismGenAndFlex} has no degenerate triangles, the framework must fall within this third variety. Moreover, it is not clear that a degenerate triangle results in a framework that can ``move."

In Section \ref{prelimCh}, we briefly introduce \textit{infinitesimal rigidity}, a stricter notion of rigidity than the intuitive one that explains the sense in which conditions like the triangle degeneracy of $V_1$ and $V_2$ give rise to flexibility. We proceed in Section \ref{slopeCh} to connect infinitesimal rigidity with edge slopes, then use this connection to express infinitesimal flexibility as an algebraic (specifically, determinantal) condition on slopes, as in the polynomials above. In Section \ref{circuitCh}, we outline and generalize Martin's method from \cite{martin2003geometry} for computing \textit{slope circuit polynomials}, or minimal algebraic dependencies among slopes. This generalization yields a simpler but equivalent determinantal condition for infinitesimal flexibility. Finally, in Section \ref{graphMinsCh}, we use this construction to characterize the edge slopes that induce infinitesimally flexible graph embeddings using edge contractions. We do so first algebraically, then geometrically, before combining the two approaches to culminate in Theorem \ref{lastThm}.

\section{Preliminaries: Infinitesimal Rigidity} \label{prelimCh}

We begin by defining bar-and-joint frameworks.

\begin{definition} \label{frameworkDef}
    A \textit{(bar-and-joint) framework} $(G,\pic)$ in $\Rr^2$ is a graph $G = (V,E)$, together with maps $\pic^V: V \rightarrow \Rr^2$ and $\pic^E: E \rightarrow \Rr^2$, which respectively realize vertices as points and edges as affine lines parametrized by $(m,b) \mapsto \{(x,y)\in \Rr^2 \mid y = mx+b\}$. These maps are subject to the incidence conditions that for every edge $e = uv \in E$, the points $\pic^V(u) = (x_u,y_u)$ and $\pic^V(v) = (x_v,y_v)$ must lie on the line $\pic^E(e)$.
\end{definition}
\begin{notation}
    We compress the pair of maps into a single symbol $\pic$, denoting a framework by $(G, \pic)$. For a vertex $v \in V$ and an edge $e \in E$, we write $\pic(v)$ for the point $\pic^V(v)$ and $\pic(e)$ for the line $\pic^E(e)$. Moreover, $\pic(V) \in \Rr^{2|V|}$ signifies a vector containing the coordinates of all vertices in a framework $(G,\pic)$.
\end{notation}

Frameworks are traditionally defined using only $\pic^V$, since in general, for an edge $e = uv$, points $\pic(u)$ and $\pic(v)$ determine a line segment connecting them. However, it will be useful to consider an edge with zero length, i.e. where $\pic(u) = \pic(v)$, to still have a specific slope, motivating our use of lines, rather than segments, to represent edges. Parametrizing lines using finite slopes requires that no edge is vertical; such embeddings form a dense open subset in the space of all embeddings of a given graph.

To facilitate discussion of the rigidity of frameworks, we establish the following convention:

\begin{notation}
    In a given graph $G = (V,E)$, $n$ denotes the number of vertices $|V|$, and $r$ denotes the number of edges $|E|$. We assign both $V$ and $E$ arbitrary fixed orderings, labeling vertices $v_1,v_2,\ldots,v_n$, for example.
\end{notation}

A framework is infinitesimally flexible if there exists a non-trivial choice of velocities for its vertices that instantaneously preserves all edge lengths. Here, the trivial choices of velocities are those that translate and/or rotate a whole framework. More precisely, given a graph $G = (V,E)$ with $n$ vertices and $r$ edges, we have a \textit{measurement map} $\mu: (\Rr^2)^n \rightarrow \Rr^r$ that maps vertex coordinates $\pic(V)$ to vectors in $\Rr^r$ containing the resulting half squared edge lengths
\begin{align*}
    \mu(x_1,y_1,x_2,y_2,\ldots,x_n,y_n) :=\left(\frac{1}{2}(x_i-x_j)^2 + \frac{1}{2}(y_i-y_j)^2\right)_{v_iv_j \in E} \ .
\end{align*}

The differential $d\mu:(\Rr^2)^n \rightarrow \Rr^r$ of this map sends velocities in the space of vertex coordinates to velocities in the space of edge lengths (squared and halved to simplify partial derivatives), so a collection of vertex velocities, i.e. $n$ velocities in $\Rr^2$, preserves edge lengths if and only if $d\mu$ maps the resulting $2n$-vector to $\vv{0} \in \Rr^r$. This property earns the $r \times 2n$ matrix $d\mu$ its name:

\begin{definition}
    The \textit{rigidity matrix} $\RM(G)$ of a graph $G$ is the differential $d\mu$ of the measurement map on frameworks of $G$. The set of \textit{infinitesimal motions} of a framework $(G,\pic)$ is the kernel of $\RM(G)\eval_\pic$, where evaluation at $\pic$ denotes the substitution of coordinate values $\pic(V)$ into the partial derivative expressions populating the matrix $d\mu = \RM(G)$.
\end{definition}

Within the space of infinitesimal motions of a given framework, the trivial infinitesimal motions are generated by a two-dimensional space of translations and a one-dimensional space of rotations. The trivial infinitesimal motions thus form a three-dimensional subspace of $\ker(\RM(G))$, and we call a framework infinitesimally rigid if these are the only infinitesimal motions it admits:

\begin{definition}
    A framework $(G,\pic)$ in $\Rr^2$ containing at least one edge is \textit{infinitesimally rigid} if it does not admit any non-trivial infinitesimal motion, or equivalently, if its rigidity matrix $\RM(G)\eval_\pic$ has nullity $3$. Otherwise, it is \textit{infinitesimally flexible}.
\end{definition}

The trivial infinitesimal motions always exist, so $3$ is the minimal dimension of $\ker(\RM(G))$, and by the rank-nullity theorem, infinitesimal rigidity is also equivalent to $\RM(G)$ having rank $2n-3$. This rank is maximal regardless of the size of the matrix and thus the number of edges in the graph. If we consider edges as constraints on how vertices can move, or equivalently their corresponding rows in $\RM(G)$ as constraints on the space $\ker(\RM(G))$ of infinitesimal motions, then for any framework with $r > 2n - 3$, these constraints must contain some redundancy, since the $r$ row vectors span a space of dimension at most $2n - 3$. We therefore have the following:

\begin{definition} \label{genMinRigDef}
    A framework is \textit{minimally infinitesimally rigid} if it is infinitesimally rigid but ceases to be so if any edge is removed. A \textit{generically minimally rigid} graph is one on which almost all frameworks are minimally infinitesimally rigid.
\end{definition}

\begin{proposition} \label{minRigEdgeCountProp}
    A minimally infinitesimally rigid framework on $n$ vertices contains $2n - 3$ edges, and thus a generically minimally rigid graph does as well.
\end{proposition}

Note that a graph is minimally generically rigid, i.e. generically rigid as defined in Section \ref{intro} and minimally so, if and only if it is generically minimally rigid. Generically minimally rigid graphs, such as the triangular prism graph $J$, have the most interesting conditions for flexibility of their frameworks, so we focus on the broader class of graphs with $r = 2n-3$ going forward.

\begin{remark}
    We drop the word ``infinitesimally" from ``generically minimally rigid" in Definition \ref{genMinRigDef} because it does not change the term's meaning when referring to a graph. In general, though, infinitesimal rigidity differs from the intuitive notion of rigidity in that infinitesimal motions, as collections of vertex velocities, do not necessarily extend to finite motions, or collections of trajectories along which vertices move with these velocities. For example, consider a degenerate triangle framework $(C_3,\pic)$ where the vertices of a $3$-cycle are all placed on some line $\ell$. Holding two of the vertices fixed and giving the third a velocity orthogonal to $\ell$ yields a non-trivial infinitesimal motion, making the framework infinitesimally flexible, but any finite movement in this direction would change the edge lengths. In differential terms, the infinitesimal motion is an element of the tangent space $T_{\pic(V)}\Rr^{2n} \cong \Rr^{2n}$ outside the tangent space  of the 3-dimensional embedded submanifold $\mu^{-1}(\mu(\pic(V))) \subset \Rr^{2n}$, along which the first directional partial derivatives of $\mu$ nevertheless vanish. Asimow and Roth explore the question of which infinitesimal motions extend to finite motions in \cite{asimow1979rigidity}, but this article deals exclusively with infinitesimal rigidity.
\end{remark}

\section{Infinitesimal Flexibility in Slope Variables} \label{slopeCh}

We now shift our focus to slopes of edges. Just as the measurement map $\mu: \Rr^{2n} \rightarrow \Rr^r$ evaluates squared edge lengths from vertex coordinates, we define an analogous slope map $\sigma:\Rr^{2n} \rightarrow \Rr^{r}$, which outputs a vector containing the slope
\begin{equation}\label{slopeDef}
    m_e = \frac{y_u - y_v}{x_u - x_v}
\end{equation}
of each edge $e=uv \in E$.

\begin{remark} \label{nonVerticalRmk}
    Beyond the stipulation that no edge is vertical, as implied by Definition \ref{frameworkDef}, this definition requires that no edge is degenerate, meaning $\pic(u) \neq \pic(v)$ for all $e = uv$. That is, in the following calculations, we exclude the frameworks where $\prod_{uv \in E} (x_u - x_v) = 0$. We later generalize to allow degenerate edges, but still forbid vertical edges, so that for each edge $uv \in E$, $x_u=x_v$ only if $y_u=y_v$ as well.
\end{remark}

We now introduce the counterpart of infinitesimal motions for the slope map: choices of vertex velocities that preserve slopes rather than lengths.

\begin{definition} [\cite{whiteley1996matroids}]
    A \textit{parallel design} of a framework $(G,\pic)$ is an element of $\ker(d\sigma\eval_\pic)$. It is \textit{trivial} if it represents a translation or dilation of the full framework.
\end{definition}

The use of the broader term ``design" anticipates our later reinterpretation of these vectors' entries as displacements (Example \ref{DMCorrSquareEx}) and coordinates (Lemma \ref{parDesignsAsCoordsLemma}), rather than velocities, of vertices. The differential $d\sigma$ is an analog of the rigidity matrix, and since we are similarly concerned only with its kernel, we divide each row of $d\sigma$ by a scaling factor, which is nonzero by Remark \ref{nonVerticalRmk}:
\begin{align*}
    \left[\frac{\partial m_e}{\partial x_u},
    \frac{\partial m_e}{\partial y_u},
    \frac{\partial m_e}{\partial x_v},
    \frac{\partial m_e}{\partial y_v}\right]
    &=
    \left[\frac{y_v-y_u}{(x_v-x_u)^2},
    -\frac{1}{x_v-x_u},
    -\frac{y_v-y_u}{(x_v-x_u)^2},
    \frac{1}{x_v-x_u}\right] \\
    &= \frac{1}{x_v-x_u} \cdot
    \left[m_e,-1,-m_e,1\right] \ .
\end{align*}
This factoring leaves a simpler matrix with the same dimensions and kernel as $d\sigma$, so that parallel designs can be equivalently defined as kernel elements of the following matrix.

\begin{definition} [L. Theran, personal communication] \label{SRDef}
    The \textit{slope rigidity matrix} $\SR(G)$ of a graph $G$ is an $r \times 2n$ matrix in which each row represents an edge, and pairs of adjacent columns correspond to coordinate pairs $(x_i,y_i) \in \Rr^2$ of vertices $v_i$, where $i \in \{1,\ldots,n\}$. The row representing each $e = uv$ has entries $(m_e,-1)$ in the columns corresponding to $u$, $(-m_e,1)$ in those corresponding to $v$, and zeros elsewhere.
\end{definition}

As discussed in Section 4.1 of \cite{whiteley1996matroids}, there is a bijection between the infinitesimal motions and parallel designs of a given framework via the following map:

\begin{definition}
    The \textit{design-motion correspondence} map $\rho: \Rr^{2n} \rightarrow \Rr^{2n}$ rotates each of the $n$ pairs of consecutive vector entries counterclockwise by $\pi/2$ as vectors in $\Rr^2$, so that
    \begin{equation*}
        \rho(x_1,y_1,x_2,y_2,\ldots,x_n,y_n) := (-y_1,x_1,-y_2,x_2,\ldots,-y_n,x_n) \ .
    \end{equation*}
\end{definition}

It is straightforward to verify that for any $e=uv\in E$ and vector $\vv{D} \in \Rr^{2n}$, the row representing $e$ in $\SR(G)$ is orthogonal to $\vv{D}$ if and only if the row representing $e$ in $\RM(G)$ is orthogonal to $\rho(\vv{D})$. Since $\vv{D}$ is a parallel design if and only if the former statement holds for all $e\in E$, and $\rho(\vv{D})$ is an infinitesimal motion if and only if the latter statement holds for all $e \in E$, it follows that $\rho$ maps parallel designs to infinitesimal motions, as desired.

\begin{example} \label{DMCorrSquareEx}
    Figure \ref{fig:DMCorrOnSquare} demonstrates two instances of this bijection for the same framework on the 4-cycle graph.
    \begin{figure}[H]
        \centering
        \includegraphics[width=0.5\linewidth]{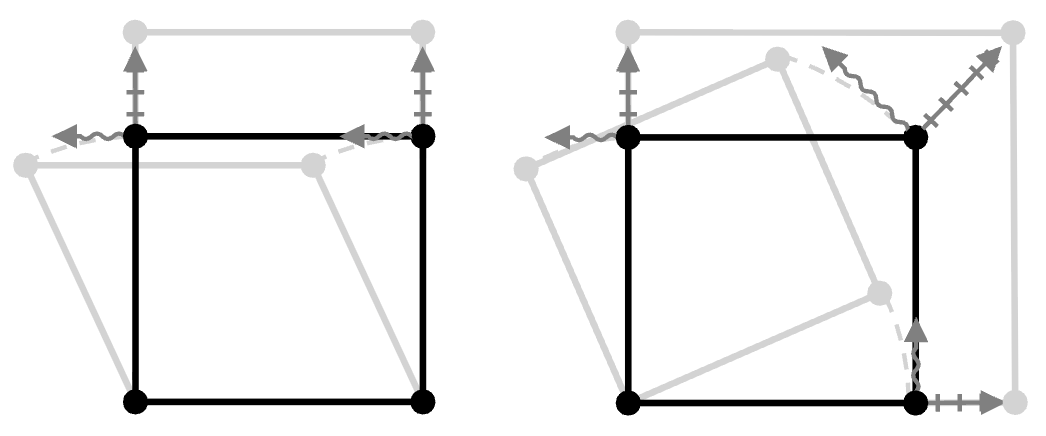}
        \captionsetup{width=0.8\textwidth}
        \caption{Two different parallel designs, shown in barred arrows, and their corresponding infinitesimal motions, shown in wavy arrows.}
        \label{fig:DMCorrOnSquare}
    \end{figure}

    Note that in both cases, extending the parallel design, or moving the vertices while maintaining slopes, simply requires translating the vertices parallel to the barred arrows. On the other hand, extending the infinitesimal motion to the trajectories shown as dashed arcs involves continuously changing velocity vectors, illustrating a difference in complexity between infinitesimal motions and parallel designs. This difference originates from the fact that maintaining slopes imposes a linear constraint on vertex coordinates, while maintaining lengths imposes a non-linear one. We can consequently think of parallel designs as vectors of displacements rather than velocities of vertices.
\end{example}

In Figure \ref{fig:DMCorrOnSquare}, the parallel design and infinitesimal motion on the left are both non-trivial, whereas both on the right are trivial. This correlation holds in general; that is, the design-motion correspondence preserves triviality:

\begin{theorem} \label{trivDesMotCorr}
    The map $\rho: \Rr^{2n} \rightarrow \Rr^{2n}$ restricts to a bijection between non-trivial parallel designs and non-trivial infinitesimal motions.
\end{theorem}
\begin{proof}
    Recall that trivial infinitesimal motions are generated by translations and rotations, while trivial parallel designs are generated by translations and dilations. It is immediate that by rotating velocity vectors, $\rho$ sends any translation to another translation in the perpendicular direction, so all that remains to be shown is that $\rho$ maps dilations to rotations. Moreover, since all dilations and rotations are generated by composing dilations and rotations about the origin with translations, we can further narrow our focus to these special cases.

    Let $(G,\pic)$ be a framework with $\pic(V) = (x_1,y_1,\ldots,x_n,y_n)$. Dilating this framework about the origin by a factor of $k\in\Rr$ moves each vertex image $\pic(v) = (x_v,y_v)$ to the point $(kx_v,ky_v)$. Hence, considering this parallel design as a vector of displacements, we see that it is represented by $\vv{D} = [(k-1)x_1,(k-1)y_1,\ldots,(k-1)x_n,(k-1)y_n]^T$. We apply $\rho$ to find that the corresponding infinitesimal motion is
    \begin{align*}
        \rho(\vv{D}) &= [-(k-1)y_1,(k-1)x_1,\ldots,-(k-1)y_n,(k-1)x_n]^T \\
        &= (k-1)[-y_1,x_1,\ldots,-y_n,x_n]^T \ .
    \end{align*}

    Since $[-y_1,x_1,\ldots,-y_n,x_n]^T$ is precisely the vector of vertex velocities representing a rotation around the origin with angular velocity $1$, it follows that $\rho(\vv{D})$ represents a rotation around the origin with angular velocity $k-1$, where positivity indicates counterclockwise rotation. Note that $k$ may be any real number, including $0$, a special case we exploit in Sections \ref{graphMinsGeoSec} and \ref{prismReturnSec}.

    In particular, $\rho(\vv{D})$ is a trivial infinitesimal motion of $(G,\pic)$, and adding translations to $\vv{D}$ to get a general trivial parallel design results in adding translations, i.e. trivial infinitesimal motions, to $\rho(\vv{D})$. Thus, we have shown that $\rho$ maps trivial parallel designs to trivial infinitesimal motions, and therefore that $\rho$ also restricts to a bijection between the respective non-trivial subspaces, as stated by Theorem 4.1.4 of \cite{whiteley1996matroids}.
\end{proof}

It follows that a framework is infinitesimally flexible if and only if it admits a non-trivial parallel design. Since this is equivalent to $\SR(G)$ having nullity greater than $3$, we can describe infinitesimal flexibility in terms of edge slopes as vanishing minors that cause the rank of $\SR(G)$ to drop. But why is this shift from lengths to slopes helpful?

Given a framework $(G,\pic)$, the set of frameworks on $G$ with the same edge slopes as $(G,\pic)$ has a vector space structure, as shown by Lemma \ref{parDesignsAsCoordsLemma}, whereas the set of frameworks with the same squared edge lengths as $(G,\pic)$ is a more complicated variety defined by quadratic relations on vertex coordinates. The design-motion correspondence demonstrates that these varieties, or more precisely the differentials of their defining functions, contain exactly the same information about the infinitesimal rigidity of $(G,\pic)$. However, the ``slope-fixing" variety, being a vector space, is isomorphic to its tangent space $\ker(\SR(G))$, making it much easier to visualize the flexibility of frameworks using slopes than lengths. In particular, parallel designs can be interpreted as vectors of not only velocities or displacements, but also vertex coordinates themselves:

\begin{lemma} \label{parDesignsAsCoordsLemma}
    Let $(G,\pic)$ be a framework on a graph $G = (V,E)$, and $\vv{D} = (x_1,y_1,\ldots,x_n,y_n) \in \Rr^{2n}$. Then $\vv{D}$ is a parallel design of $(G,\pic)$, i.e. $\vv{D} \in \ker(\SR(G)\eval_\pic)$, if and only if $\vv{D}$, as a vertex coordinate vector in $(\Rr^2)^n$, represents a framework in which each edge slope $m_e$ takes the same value as in $(G,\pic)$.
\end{lemma}
\begin{proof}
    Consider the dot product of $\vv{D}$ with the row $[\ldots,m_e,-1,\ldots,-m_e,1,\ldots]$ representing an edge $e$ in $\SR(G)$. Recall that $\vv{D}$ is a parallel design of $(G,\pic)$ if and only if all such dot products vanish.

    Expanding this dot product, letting $e = uv$, yields
    \begin{gather}
        0 = m_e x_u - y_u - m_e x_v + y_v = m_e (x_u - x_v) - (y_u - y_v) \nonumber \\
        \iff y_u - y_v = m_e (x_u - x_v) \label{eq4} \ .
    \end{gather}
    This relation is simply the definition of a slope, as given in Equation \ref{slopeDef}. It is thus equivalent to the points $(x_u,y_u)$ and $(x_v,y_v)$ lying on some line with slope $m_e$. Therefore, Equation \ref{eq4} holds for all edges $e$ if and only if the points $((x_i,y_i)\mid i \in \{1,\ldots,n\})$ can be connected by lines according to $G$ to form a framework $(G,\pQ)$ with the same edge slopes $(m_e \mid e \in E)$ as $(G,\pic)$.
\end{proof}

In other words, the space of parallel designs of a framework $(G,\pic)$ is also the space of vertex coordinate vectors of frameworks $(G,\pQ)$ with the same edge slopes as $(G,\pic)$. These frameworks may contain edges with zero length; we represent such an edge $e = uv$ as a line $\pQ(e)$ with slope $m_e$ through the point $\pQ(u) = \pQ(v) \in \Rr^2$.

\begin{theorem} \label{flexRedrawingThm}
    A framework $(G,\pic)$ is infinitesimally flexible if and only if there exists a framework $(G,\pQ)$ that shares the same edge slopes as $(G,\pic)$ but is not related to it by any composition of dilations and translations.
\end{theorem}
\begin{proof}
    Assume such a framework $(G,\pQ)$ exists. The vector of displacements moving $(G,\pic)$ to $(G,\pQ)$ and the vector of vertex coordinates in $(G,\pQ)$ are both non-trivial parallel designs of $(G,\pic)$. These non-trivial parallel designs correspond via $\rho$ to non-trivial infinitesimal motions of $(G,\pic)$. Conversely, any non-trivial infinitesimal motion $\vv{M}$ of $(G,\pic)$ can be used to construct a framework $(G,\pQ)$ with the desired properties by reversing this reasoning, viewing $\rho^{-1}(\vv{M})$ as a vector of either displacements or coordinates of vertices.
\end{proof}

\begin{notation}
    We will often write $e$ in algebraic expressions to signify the slope $m_e$, and when the framework $(G,\pic)$ being referenced is clear, we will also denote the line $\pic(e)$ as simply $e$.
\end{notation}

\section{Spanning Tree Matrices and the Flexibility Variety} \label{circuitCh}

In Section \ref{slopeCh}, we found that a framework $(G,\pic)$ is infinitesimally flexible if and only if $\SR(G)\eval_\pic)$ has nullity greater than $3$, or equivalently $\rank(\SR(G)\eval_\pic))<2n-3$. For a minimally rigid graph, whose slope rigidity matrix has $2n-3$ rows by Proposition \ref{minRigEdgeCountProp}, this is equivalent to the vanishing of all $\binom{2n}{3}$ different $(2n-3)\times(2n-3)$ minors of $\SR(G)$.

In this section, we express infinitesimal flexibility with a similar rank condition on a different matrix, called the spanning tree matrix. This new condition requires only $(n-1)$ different minors to vanish, but both collections of polynomials must have the same vanishing locus:

\begin{definition}
    The \textit{flexibility variety} $\Ff(G) \subseteq \Rr^r$ of a graph $G = (V,E)$, where $r = |E|$, is the vanishing locus of all $(2n-3)\times(2n-3)$ minors of $\SR(G)$. It is therefore also the set of slope tuples $\mTuple \in \Rr^r$ such that any framework $(G,\pic)$ with slopes $\mTuple$ is infinitesimally flexible.
\end{definition}

\begin{notation}
    We write $\mTuple$ to denote a collection of $r$ slopes for the edges in a graph $G$. We use the term ``tuple" for such collections to emphasize that they are simply points in $\Rr^r$ at which polynomials are evaluated, rather than vectors that undergo or result from linear maps.
\end{notation}

This definition implies that the frameworks on a given graph sharing the same slopes are either all infinitesimally flexible or all infinitesimally rigid. The latter case occurs if and only if these frameworks are all related to one another by dilations and translations, as seen in Theorem \ref{flexRedrawingThm}.

In \cite{white1983algebraic}, White and Whiteley construct algebraic relations on vertex coordinates that determine infinitesimal flexibility in frameworks on generically minimally rigid graphs. They refer to these relations as the ``pure condition" and provide several examples, including the triangular prism graph $J$, in their Table $1$. Our $\Ff(G)$ is the image of the variety defined by the pure condition in $\Rr^{2n}$ under the slope map $\sigma$.

In the following subsection, we reproduce Martin's construction in \cite{martin2003geometry} of the spanning tree matrix of $K_4$, the complete graph on $4$ vertices. We use this graph with $2n-2$ edges to introduce the spanning tree matrix before constructing the flexibility variety from this matrix in Section \ref{MTFlexSec}.

\subsection{Constructing the Spanning Tree Matrix}

A specific type of framework must first be excluded from all discussion of relations on slopes:

\begin{definition}
    A framework $(G,\pic)$ of a graph $G=(V,E)$ is \textit{trivial} if all vertices $v \in V$ are mapped to the same point $\pic(v)$, and \textit{non-trivial} otherwise. That is, a non-trivial framework contains some edge of non-zero length.
\end{definition}

Trivial frameworks allow all edges to take any slope, so no non-zero polynomial relation can extend to all trivial frameworks. Moreover, all edges in these frameworks have zero length, and such
an edge is infinitesimally flexible as a sub-framework with two vertices: its rigidity matrix is a $1\times4$ matrix of zeroes and thus has nullity $4$. At the same time, dilating any framework about any point by a factor of $0$ yields a trivial framework, so the framework $(G,\pQ)$ in Theorem \ref{flexRedrawingThm} must be non-trivial.

We define the spanning tree matrix here, then proceed to illustrate its origin concretely through an example.

\begin{definition} \label{MTDef}
    Let $G = (V,E)$ be a graph with a spanning tree $T \subseteq E$ and a fixed choice of edge orientations, and let $(e,f) \in T \times(E\setminus T)$. If $e$ is not in the cycle of $T \cup f$, then let $c_{ef}^T := 0$. If $e$ is in this cycle, then $c_{ef}^T := 1$ if $e$ and $f$ have the same orientation in the cycle, and $c_{ef}^T := -1$ otherwise. With coefficients thus defined, the \textit{spanning tree matrix} of $G$ with respect to $T$ is
    \begin{equation*}
        M_T(G) := [c_{ef}^T(m_e-m_f)]_{e \in T, f \in E \setminus T} \ ,
    \end{equation*}
    where $e$ and $f$ correspond to columns and rows respectively.
\end{definition}

Since $T$ is a tree, we have $|T| = n-1$, so the number of rows in $M_T(G)$ is $|E\setminus T| = r - (n-1)$, and for a fixed tuple $\mTuple$ of slopes, the matrix is a linear map $M_T(G)\eval_\mTuple: \Rr^{n-1} \rightarrow \Rr^{r-n+1}$. As discussed below, we are concerned only with the rank of $M_T(G)$, so the ordering of its rows and columns can be chosen arbitrarily. Changing the orientation of an edge simply changes the signs in its representative row or column, which preserves rank as well.

Recall that we constructed the slope rigidity matrix as a linear map sending vectors of vertex velocities to derivatives of edge slopes. The following terms are fundamental to similarly conceiving of the spanning tree matrix as a linear map:

\begin{definition}
    Given a framework $(G,\pic)$ on a graph $G = (V,E)$ and an edge $e = uv \in E$, let $(x_u,y_u):=\pic(u)$ and $(x_v,y_v):=\pic(v)$. We refer to $x_e := x_u - x_v$ and $y_e := y_u-y_v$ as the \textit{horizontal length} and \textit{vertical length} of $e$, respectively. The signs of these values depend on an ordering of $u$ and $v$, i.e. a choice of orientation on $e$.
\end{definition}

We now construct the spanning tree matrix of $K_4$ by combining multiple relations on its slopes into a single matrix equation. First, observe that no relations on slopes exist for a tree graph because, intuitively, in a framework on a tree, all edges can rotate freely. In particular, this holds for any spanning tree $T$ of a graph $G = (V,E)$, so relations on slopes come from cycles in $G$. We enumerate these relations by considering the cycle that each edge in $E \setminus T$ creates when added to $T$, one at a time. These relations imply all possible relations because the cycles generate the first homology of $G$ as $1$-chains; that is, every cycle in $G$ is some combination of these $|E\setminus T|$ cycles.

\begin{figure}[H]
    \centering
    \includegraphics[width=0.25\linewidth]{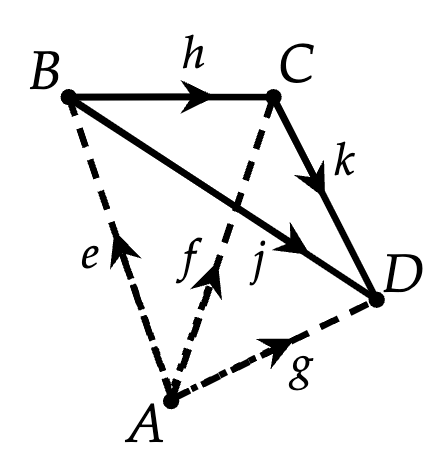}
    \captionsetup{width=0.8\textwidth}
    \caption{A framework $(K_4,\pic)$ and choice of edge orientations, with a spanning tree $T = \{e,f,g\}$ in dashed lines.}
    \label{fig:K4_SpTree}
\end{figure}

Consider the spanning tree $T = \{e,f,g\}$ in Figure \ref{fig:K4_SpTree}. Aiming to find the general form of a relation on slopes, we first consider the one created by the cycle in $T \cup h$. We orient each edge based on the alphabetical ordering of vertex labels, defining $x_e := x_B - x_A$, for instance.

The unique cycle in $T \cup h$ consists of $e$, $f$, and $h$. A given collection of values for $x_e$, $x_f$, and $x_h$ realizes this cycle if and only if traveling around the cycle accumulates zero total vertical displacement. As shown in Equation \ref{xRelation}, we assume zero net horizontal displacement in expressing all horizontal lengths in terms of those in the spanning tree. We convert the condition that this cycle closes from a relation on vertical lengths to a relation on slopes and horizontal lengths in $T$:
\begin{align}
    0 &= (y_C - y_B) + (y_B - y_A) + (y_A - y_C) \\
    &= y_h + y_e - y_f \nonumber \\   
    &= m_h x_h + m_e x_e - m_f x_f  \nonumber \\
    &= m_h(x_f - x_e) + m_e x_e - m_f x_f  \nonumber \\
    &= (m_e - m_h)x_e - (m_f - m_h)x_f \nonumber \\
    &= [1(m_e - m_h), -1(m_f - m_h), 0(m_g - m_h)] \cdot [x_e, x_f, x_g]^T \nonumber \ ,
\end{align}
where the fourth equality follows from the fact that
\begin{equation} \label{xRelation}
    x_h = x_C - x_B = (x_C-x_A) + (x_A - x_B) = x_f - x_e \ .
\end{equation}

The remaining edges $j$ and $k$ in $E \setminus T$ yield similar linear constraints, and the three constraints can be combined into a matrix equation:
\begin{equation} \label{MTEq}
    \begin{bNiceMatrix}[first-row,first-col,nullify-dots]
            & (e) & (f) & (g) \\
        (h) & m_e-m_h & -(m_f-m_h) & 0 \\
        (j) & m_e-m_j & 0 & -(m_g-m_j) \\
        (k) & 0 & m_f-m_k & -(m_g-m_k)
    \end{bNiceMatrix}
    \;
    \begin{bmatrix}
        x_e \\ x_f \\ x_g
    \end{bmatrix}
    \; = \;
    \begin{bmatrix}
        0 \\ 0 \\ 0
    \end{bmatrix}
\end{equation}
This matrix is the spanning tree matrix $M_T(K_4)$ of $K_4$ with respect to $T$. Observe that its non-zero entries are of the form $\pm(m_r - m_s)$, and each entry corresponds to a pair of edges $(r,s) \in T \times (E \setminus T)$ determined by its column and row respectively. Moreover, the entry representing a given pair $(r,s)$ is determined by edge orientations and exclusion of edges from relevant cycles, as in Definition \ref{MTDef}.

As shown in Equation \ref{MTEq}, the spanning tree matrix takes a vector of horizontal lengths in $T$ and outputs a vector of the vertical displacements accumulated by traveling around the cycle in each subgraph $T\cup e$. These displacements are all $0$ for any valid collection of horizontal lengths, so the slope tuple $\mTuple$ and horizontal length vector $X_T$ of any given framework on $G$ must satisfy $M_T(G)\eval_{\mTuple} \cdot X_T = \mathbf{0}$.

\begin{notation}
    We write $X_T$ to denote a vector of horizontal lengths in a spanning tree $T$.
\end{notation}

A framework is non-trivial if and only if any spanning tree of the underlying graph contains some edge of non-zero horizontal length, so trivial frameworks are exactly those where $X_T = \mathbf{0}$. Hence, in a non-trivial framework $(G,\pic)$, $X_T\eval_\pic$ is a non-zero element of $\ker(M_T(G))$, and it follows that $\mTuple \in \Rr^r$ is the slope tuple of some non-trivial framework on $G$ if and only if $M_T(G)\eval_\mTuple$ has a non-trivial kernel. When $M_T(G)$ is square, this is equivalent to the vanishing of a single polynomial:

\begin{definition}
    For a graph $G$ with $r=2n-2$, meaning $r-(n-1) = n-1$ and $M_T(G)$ is square, the \textit{tree polynomial} of $G$ is defined up to sign as $\tau(G) = \det(M_T(G))$ for any spanning tree $T \subset E$.
\end{definition}

This definition hinges upon the surprising fact that $\det(M_T(G))$ is invariant, up to sign, with respect to the choice of a spanning tree $T$. Martin explains this fact above Definition 5.3 of \cite{martin2003geometry}, and a more detailed proof is given in \cite{grinspan2026slope}.

The tree polynomial $\tau(G)$ is especially important when $G$ is a specific type of graph:

\begin{definition} [\cite{graver1993combinatorial}, Theorem 4.3.1]
    A \textit{rigidity circuit} is a graph $G$ such that $r = 2n-2$, but every subgraph $G' = (V'\subseteq V, E'\subsetneq E)$ has $r' \leq 2n' - 3$, where $n' = |V'|$ and $r' = |E'|$. The tree polynomial of a rigidity circuit is called its \textit{slope circuit polynomial}.
\end{definition}

The defining property of a rigidity circuit $G$ is that its slopes are minimally algebraically dependent, meaning that some algebraic relation on them must hold across all non-trivial frameworks on $G$, but if any edge is removed, then the remaining slopes are algebraically independent, not satisfying any relation. By Theorem 4.5 of \cite{martin2003geometry}, independence of lengths is equivalent to independence of slopes, so the lengths in a rigidity circuit are also minimally dependent. Therefore, a rigidity circuit satisfies a minimally supported relation on its lengths, called the \textit{length circuit polynomial}. The slope circuit polynomial is the analogous polynomial on its slopes.

In \cite{malic2023computing}, Malić and Streinu compute the length circuit polynomials of ten different rigidity circuits, and we have computed the slope circuit polynomials of the same graphs, by constructing spanning tree matrices of each and taking their determinants. Appending the results to their Table 1, we see that the slope circuit polynomials have significantly smaller degrees and numbers of terms than their counterparts in lengths. Refer to \cite{malic2021combinatorial} and \cite{malic2023computing} for descriptions of the graphs and details of the methods Malić and Streinu introduce for computing length circuit polynomials.
\begin{table}[H]
\centering
\caption{Complexity of Circuit Polynomials on Lengths and Slopes}
\label{polyTable}
\begin{tabular}{|c|cc|cc|}
\hline
\multirow{2}{*}{Rigidity Circuit}                  & \multicolumn{2}{c|}{Length Polynomial} & \multicolumn{2}{c|}{Slope Polynomial} \\ \cline{2-5} 
                                          & \multicolumn{1}{c|}{\# Terms}  & Degree & \multicolumn{1}{c|}{\# Terms} & Degree \\ \hline
$K_4$                                     & \multicolumn{1}{c|}{22}        & 3      & \multicolumn{1}{c|}{12}       & 3      \\ \hline
$W_4$ (4-wheel)                      & \multicolumn{1}{c|}{843}       & 8      & \multicolumn{1}{c|}{28}       & 4      \\ \hline
2D double banana                          & \multicolumn{1}{c|}{1752}      & 8      & \multicolumn{1}{c|}{72}       & 5      \\ \hline
$W_5$ (5-wheel)                      & \multicolumn{1}{c|}{273123}    & 20     & \multicolumn{1}{c|}{60}       & 5      \\ \hline
Desargues-plus-one                        & \multicolumn{1}{c|}{658175}    & 20     & \multicolumn{1}{c|}{68}       & 5      \\ \hline
$K_{3,3}$-plus-one                        & \multicolumn{1}{c|}{1018050}   & 18     & \multicolumn{1}{c|}{72}       & 5      \\ \hline
2D double banana $\oplus_{16} K_4^{1567}$ & \multicolumn{1}{c|}{1053933}   & 20     & \multicolumn{1}{c|}{168}      & 6      \\ \hline
2D double banana $\oplus_{56} K_4^{4567}$ & \multicolumn{1}{c|}{2579050}   & 20     & \multicolumn{1}{c|}{168}      & 6      \\ \hline
2D double banana $\oplus_{45} K_4^{4578}$ & \multicolumn{1}{c|}{3413204}   & 20     & \multicolumn{1}{c|}{432}      & 7      \\ \hline
2D double banana $\oplus_{56} K_4^{5678}$ & \multicolumn{1}{c|}{9223437}   & 20     & \multicolumn{1}{c|}{432}      & 7      \\ \hline
\end{tabular}
\end{table}

The comparative simplicity of computation in slopes rather than lengths, which we observed in Example \ref{DMCorrSquareEx}, is thus substantiated quantitatively.

The tree polynomial of a graph $G$ vanishes at $\mTuple \in \Rr^r$ if and only if there exists some non-trivial framework on $G$ with slopes $\mTuple$, and it is defined only when $G$ has $2n-2$ edges. In order to connect infinitesimal flexibility to spanning tree matrices, tree polynomials, and specifically slope circuit polynomials, we now return to minimally generically rigid graphs, in which $r = 2n - 3$.

\subsection{Applying the Spanning Tree Matrix to Infinitesimal Flexibility} \label{MTFlexSec}

 For a minimally rigid graph $G$, any spanning tree matrix $M_T(G)$ has $(2n-3)-(n-1) = (n-2)$ rows and $(n-1)$ columns.

Recall that inputs of $M_T(G)$ as a linear map are vectors $X_T := (x_u-x_v\mid uv = e\in T)$ of horizontal edge lengths in the spanning tree $T$. Thus, disregarding translations, which preserve horizontal lengths, frameworks on $G$ with slopes $\mTuple$ are in bijection with kernel elements of $M_T(G)\eval_\mTuple$. Moreover, dilating a framework scales all horizontal lengths uniformly, hence scaling $X_T$ as well.

In other words, two frameworks $(G,\pic)$ and $(G,\pQ)$ are connected by dilations and translations if and only if $X_T\eval_\pic$ and $X_T\eval_\pQ$ are linearly dependent. Therefore, by Theorem \ref{flexRedrawingThm}, $\mTuple \in \Rr^r$ is in $\Ff(G)$ if and only if $M_T(G)\eval_\mTuple$ has nullity greater than $1$, or equivalently rank less than $n-2$. The flexibility variety is therefore the vanishing locus of the following ideal:

\begin{definition} \label{flexIdealDef}
    Let $G$ be a graph with $r = 2n-3$ and $T$ be a spanning tree of $G$. The \textit{flexibility ideal of $G$ with respect to $T$} is generated by the $(n-2)\times(n-2)$ minors of $M_T(G)$.
\end{definition}

Specifying a spanning tree $T$ associated with a flexibility ideal is necessary because the $(n-2)\times(n-2)$ minors of $M_T(G)$ may depend on our choice of $T$, unlike the determinant $\tau(G)$ of a square $M_T(G)$, so it is not clear that the ideal they generate is invariant with respect to this choice. However, all choices of $T$ must yield the same flexibility variety, since the flexibility of a given framework is clearly independent of the spanning tree used in calculations. Therefore, the flexibility ideals all share the same radical, namely the ideal $I(\Ff(G))$ of the flexibility variety, and if they are radical themselves, then all flexibility ideals of a graph $G$ are in fact identical.

\begin{question}
    Is the flexibility ideal of a graph $G$ with respect to a spanning tree $T$ radical in general?
\end{question}

We have found empirically that flexibility ideals are radical for all generically minimally rigid graphs on six vertices or fewer, including the triangular prism graph. If this holds in general, then the phrase ``with respect to $T$" in Definition \ref{flexIdealDef} is superfluous.

\begin{example} \label{prismComputeEx}
    Recall that the varieties $V_1$, $V_2$, and $V_3$ listed in Section \ref{intro} make up the flexibility variety $\Ff(J)$ of the triangular prism graph. These ``sub-varieties" are defined by the minimal prime ideals of the flexibility ideal with respect to the spanning tree $\{b,e,f,g,i\}$. If we were working over an algebraically closed field, like $\Cc$, the sub-varieties would thus be the irreducible components of $\Ff(J)$. However, over $\Rr$, prime ideals do not necessarily define irreducible varieties. For example, $x^2+y^2+z^2(z-1)^2$ is irreducible over $\Cc$, so its principal ideal is prime, but its real vanishing locus is $\{(0,0,0),(0,0,1)\} = V(\langle x,y,z\rangle) \cup V(\langle x,y,z-1 \rangle) \subset \Rr^3$. Therefore, even when the defining polynomials are irreducible, as they are in this instance by Theorem 5.4 of \cite{martin2003geometry}, the sub-varieties may be unions of irreducible components in $\Rr^r$. Regardless, we have $\bigcup_{i=1}^3 V_i = \Ff(J)$.
    
    The Macaulay2 code in Appendix C.3 of \cite{grinspan2026slope} carries out the computation. Aside from the simpler $V_1$ and $V_2$, which we established in Section \ref{intro} as representing frameworks with degenerate triangles, the computation yields the following defining polynomials for $V_3$:
    \begin{align*}
        p_1 :=\ &abg - bcg - ach +
         bch - bgh + cgh - abi + aci - agi + bgi + ahi - chi \\
        p_2 :=\ &abd - bcd - ace + bce - bde + cde - abf + acf - adf + bdf + aef - cef \\
        p_3 :=\ &bceg - bdeg - bcfg + bdfg - bcdh + cdeh + bcfh - cefh + bdgh - cegh \\
        & - bfgh + cfgh - dfgh + efgh + bcdi - bcei + bdei - cdei - bdfi\\
        & + cefi - bdgi + degi + bfgi - efgi + cehi - dehi - cfhi + dfhi \\ 
    \end{align*}
    These polynomials  notably have the same degrees and numbers of terms as the slope circuit polynomials of $K_4$ and $W_4$ listed in Table \ref{polyTable}. Indeed, it can be verified that they are the slope circuit polynomials of \textit{edge contractions} of $J$:
\end{example}

\begin{definition}
    An \textit{edge contraction} on a graph $G = (V,E)$ is the operation (or its result $G/e$) of \textit{contracting} an edge $e = uv \in E$. To contract $e$ is to remove it and identify its endpoints $u$ and $v$ so that any edge besides $e$ that was initially incident to either $u$ or $v$ becomes incident to a new vertex $w$ that replaces both. We denote the result of contracting all edges in some set $F \subseteq E$ as $G/F$; this is well-defined because edge contraction operations commute.
\end{definition}

\begin{figure}[H]
        \centering
        \includegraphics[width=0.65\linewidth]{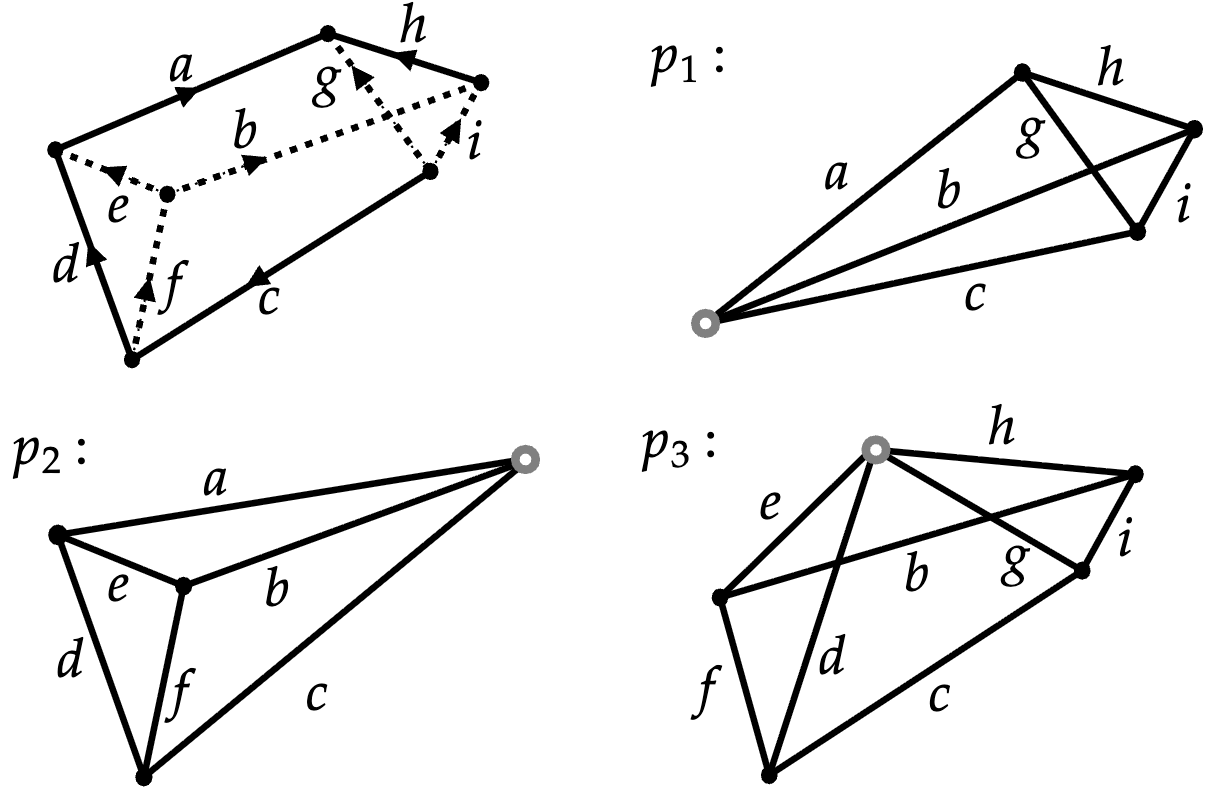}
        \captionsetup{width=0.8\textwidth}
        \caption{The choice of a spanning tree (dotted) and edge orientations used to calculate $V_1$, $V_2$, and $V_3$; and the edge contractions of $J$ whose slope circuit polynomials define $V_3$, with their contracted edges indicated with open circles.}
        \label{fig:PrismEdgeContr}
\end{figure}

Specifically, the defining polynomials of $V_3$ are the slope circuit polynomials of the following edge contractions, illustrated in Figure \ref{fig:PrismEdgeContr}:

\begin{align*}
    p_1 =\ &\tau(J/\{d,e,f\}\cong K_4) \\
    p_2 =\ &\tau(J/\{g,h,i\}\cong K_4) \\
    p_3 =\ &\tau(J/a \cong W_4) 
\end{align*}

Why do the tree polynomials of these particular edge contractions of $J$ appear in its flexibility variety, and more generally, how are edge contractions related to infinitesimal flexibility?

\section{Edge Contractions in Flexibility Varieties} \label{graphMinsCh}

As we investigate the appearance of circuit polynomials of edge contractions in the flexibility variety of the prism graph, particularly in $V_3$, we make frequent use of the following term:

\begin{definition}
    Let $G = (V,E)$ be a graph, and $\mTuple \in \Rr^r$ be a potential slope tuple for $E$. An edge $e = uv$ is \textit{non-trivially contractible for $\mTuple$} if there exists a non-trivial framework $(G,\pic)$ with slopes $\mTuple$ where $\pic(u) = \pic(v)$, i.e. $e$ has length $0$. We then say that $(G,\pic)$ \textit{contracts} $e$.
\end{definition}

Contracting an edge $e$ (or edge set $F$) corresponds to ``collapsing'' it in Section 6 of \cite{martin2003geometry}, where Martin uses the term to describe the irreducible components of the space of all frameworks on a given graph.

\begin{notation}
    Given a graph $G = (V,E)$, an edge $e\in E$, and a potential slope tuple $\mTuple \in \Rr^r$ for $E$, we write $\mTuple\setminus e$ to signify the tuple $\mTuple$ with the slope of $e$ removed. Similarly, removing the slopes of all edges in some set $F\subseteq E$ results in a tuple that we denote by $\mTuple\setminus F$.
\end{notation}

Note that starting with a framework $(G,\pic)$ that contracts an edge $e$, removing $\pic(e)$, and identifying $u$ and $v$ with a new vertex $w$ yields a framework on $G/e$:

\begin{remark} \label{edgeContEquivalenceRmk}
    A framework $(G,\pic)$ with slopes $\mTuple$ that contracts an edge $e = uv$ induces a framework $(G/e,\pQ)$ with slopes $\mTuple\setminus e$ and a new vertex $w$, where $\pQ(w) = \pic(u) = \pic(v)$.
\end{remark}

The following result, which we prove later, encapsulates the connection between edge contractions and framework flexibility:

\begin{theorem} \label{graphMinFlexThm}
    Let $G$ be a graph with $r = 2n - 3$, and $T$ be any spanning tree of $G$. A non-trivial framework $(G,\pic)$ with slopes $\mTuple \in \Rr^r$ is infinitesimally flexible if and only if every edge $e \in T$ is non-trivially contractible for $\mTuple$.
\end{theorem}

\begin{example}
    We observe this property in an infinitesimally flexible framework on the triangular prism graph.
    \begin{figure}[H]
        \centering
        \includegraphics[width=0.65\linewidth]{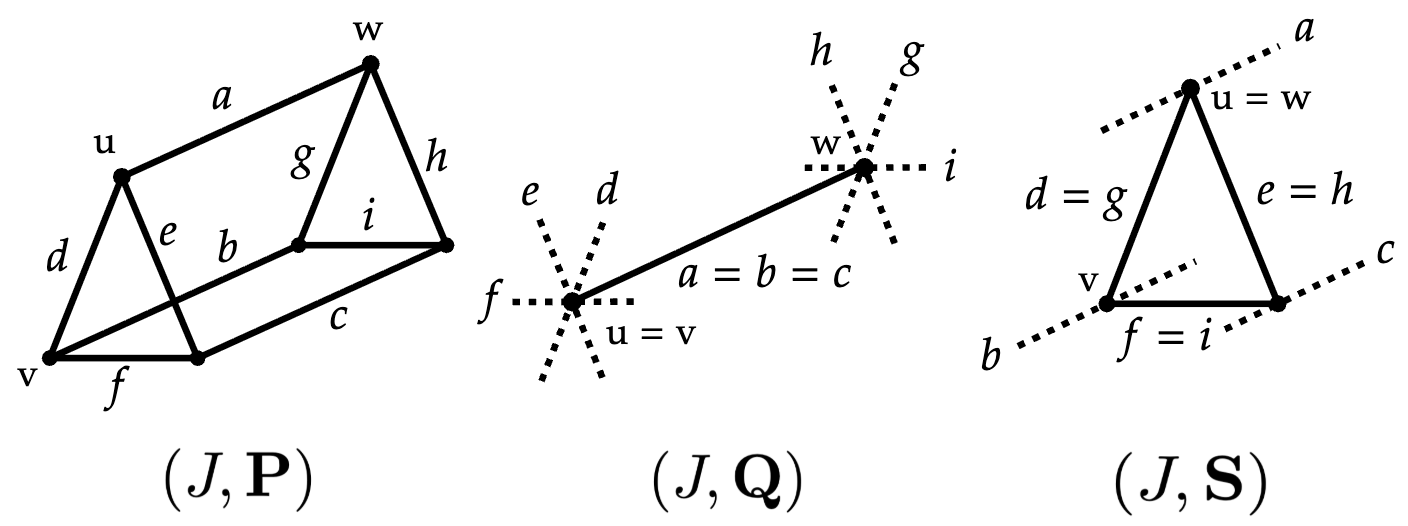}
        \captionsetup{width=0.8\textwidth}
        \caption{Three different frameworks on the triangular prism graph $J$, all sharing the same edge slopes.}
        \label{fig:PrismNonTrivContr}
    \end{figure}
    The frameworks $(J,\pQ)$ and $(J,\pS)$ are both non-trivial. The former contracts $d$, $e$, $f$, $g$, $h$, and $i$, while the latter contracts $a$, $b$, and $c$. Therefore, letting $\mTuple$ be the tuple of slopes in $(J,\pic)$, every edge in $J$ contracts non-trivially for $\mTuple$, and in particular, any spanning tree $T$ of $J$ is composed of edges that contract non-trivially for $\mTuple$. Theorem \ref{graphMinFlexThm} states that this is equivalent to all three frameworks being infinitesimally flexible.
\end{example}

In the ensuing subsections, we develop two different perspectives on this connection, which lead to two contrasting proofs of Theorem \ref{graphMinFlexThm}. The first perspective yields a briefer proof of the theorem, whereas the second lends itself to generalization to multiple edge contractions, which we find in Section \ref{prismReturnSec} to be vital in interpreting the triangular prism graph's flexibility variety.

\subsection{The Algebraic Perspective} \label{graphMinsAlgSec}

We first take the more direct approach to proving the theorem by observing that both statements are defined by the vanishing of the same collection of polynomials.

\begin{lemma} \label{minorMinorLemma}
    Let $T$ be a spanning tree of a graph $G$ with $r = 2n-3$. The $(n-2)\times(n-2)$ minors of $M_T(G)$ are exactly the tree polynomials $\{\tau(G/e)\mid e\in T\}$.
\end{lemma}
\begin{proof}
    Since $M_T(G)$ is an $(n-2) \times (n-1)$ matrix, the $(n-2)\times(n-2)$ minors of $M_T(G)$ are the determinants of the square matrices resulting from removing one column of $M_T(G)$. Since each column corresponds to an edge $e \in T$, there are exactly $n-1$ of these minors, each associated with an edge in $T$. Removing the column of an edge $e$ results in the spanning tree matrix of $G/e$, using the spanning tree $T/e$. This is because in each row, the matrix entries not corresponding to $e$ remain unchanged; accordingly, when $e$ is contracted, the unique cycle in a graph $T\cup\{f\}$, where $f \notin T$, stays the same, including edge orientations, except that $e$ disappears from it.

    Therefore, taking a $(n-2)\times(n-2)$ minor of the spanning tree matrix, i.e. removing a column and taking the determinant, yields the same result as contracting an edge in $T$ and calculating the tree polynomial $\tau(G/e)$ of the resulting graph.
\end{proof}

Equipped with this connection between edge contractions of $G$ and matrix minors of $M_T(G)$, we can express infinitesimal flexibility in terms of both.

\begin{proof} [Proof 1 (of Theorem \ref{graphMinFlexThm})]
    Recall that a framework $(G,\pic)$ is infinitesimally flexible if and only if the spanning tree matrix $M_T(G)\eval_\pic$ has a nullity of at least $2$. Since $M_T(G)$ has domain $\Rr^{n-1}$, this is equivalent to having a rank of at most $n-3$, which in turn is equivalent to all of its $(n-2)\times(n-2)$-minors vanishing for the slopes $\mTuple$ in $(G,\pic)$. Call this condition $(\dagger)$.

    On the other hand, an edge $e\in T$ is non-trivially contractible for $\mTuple$ if and only if there exists a non-trivial framework on $G/e$ with slopes $\mTuple \setminus e$, as mentioned in Remark \ref{edgeContEquivalenceRmk}. Since an edge contraction removes exactly one vertex and one edge, $G/e$ contains $n' := n-1$ vertices and $r' := r - 1 = 2n-4 = 2n'-2$ edges. Hence, its spanning tree matrix $M_{T/e}(G/e)$ is square, and it has a tree polynomial $\tau(G/e)$. This tree polynomial vanishing at $\mTuple\setminus e$ is equivalent to the existence of a non-trivial framework on $G/e$ with slopes $\mTuple\setminus e$. Therefore, every edge $e \in T$ is non-trivially contractible for $\mTuple$ if and only if the tree polynomials $\{\tau(G/e)\mid e\in T\}$ all vanish at $\mTuple$. Call this condition $(\ddagger)$.

    By Lemma \ref{minorMinorLemma}, $(\dagger)$ and $(\ddagger)$ are equivalent, and we are done.
\end{proof}

\begin{remark}
    A very similar observation to Lemma \ref{minorMinorLemma} yields a new view of Theorem 5.1 in \cite{white1983algebraic}: just as removing a column of $M_T$ leaves the spanning tree matrix of an edge contraction, removing a row represents deletion of the corresponding edge. In a 1-overbraced framework, where $r=2n-2$ and the spanning tree matrix is $(n-1)\times(n-1)$, the condition that some $G-e$ is isostatic, or infinitesimally rigid, is equivalent to the existence of $n-2$ independent rows in $M_T$, i.e. $\rank(M_T) = n-2$ (assuming a non-trivial framework). For any $f \in E \setminus T$, the pure condition $C(G-f)$ vanishes if and only if the remaining $n-2$ rows of $M_T$ still have a non-trivial linear dependence, or equivalently, there is a non-trivial stress on $G$ supported on $E\setminus \{f\}$, in accordance with White and Whiteley's Theorem 5.1.
\end{remark}

\subsection{The Geometric Perspective} \label{graphMinsGeoSec}

We now complement the algebraic explanation for Theorem \ref{graphMinFlexThm} with its underlying geometric intuition, interpreting the result in terms of infinitesimal motions, parallel designs, and the correspondence between them. Along the way, we observe how framework-specific rigid components (distinct from the generic rigid components, given by the pebble game introduced in \cite{jacobs1997pebble}) manifest in the space of parallel designs.

\begin{definition}
    Let $(G,\pic)$ be a framework on a graph $G = (V,E)$ with $e \in E$. Let $S \subseteq E$ be the maximal edge set containing $e$ with the property that $(H_S,\pic\eval_{H_S})$ is infinitesimally rigid, where $H_S$ is the subgraph of $G$ spanned by $S$. Then $H_S$ is the \textit{rigid component of $e$ in $(G,\pic)$}.
\end{definition}

A given edge $e$ has only one rigid component in $(G,\pic)$, making this definition well-defined, because if $e$ were contained in two distinct maximal infinitesimally rigid sub-frameworks $(H, \pic\eval_H)$ and $(K, \pic\eval_K)$, then their union $(H\cup K, \pic\eval_{H\cup K})$ would also be infinitesimally rigid, contradicting the maximality of both. To see why the union must be infinitesimally rigid, note that given any infinitesimal motion on $(H\cup K, \pic\eval_{H\cup K})$, we can add some trivial infinitesimal motion to get a motion that fixes edge $e$, a process referred to in \cite{white1983algebraic} as a ``tie-down" of $e$. The resulting infinitesimal motion must then fix both $(H, \pic\eval_H)$ and $(K, \pic\eval_K)$ by virtue of both being infinitesimally rigid frameworks containing $e$, but this means that it fixes their union as well.

The parallel designs of a given framework encode information about these rigid components:

\begin{lemma} \label{edgeContRigCompLemma}
    Let $(G,\pic)$ be a framework with slopes $\mTuple$, and $e = uv$ be an edge in $G$ such that $\pic(u) \neq \pic(v)$; that is, $e$ has non-zero length. If $w \notin\{u,v\}$ is a vertex in the rigid component of $e$ in $(G,\pic)$, then any framework $(G,\pQ)$ contracting $e$ must satisfy $\pQ(w) = \pQ(u) = \pQ(v)$ (where the second equality holds by assumption).
\end{lemma}

\begin{proof}
    Let $O$ be the point $\pQ(u) = \pQ(v)$. Consider the parallel design $\vv{D}$ of $(G,\pic)$ containing the vertex displacement vectors that move $\pic(V)$ to $\pQ(V)$; that is, for each $p\in V$, the coordinate pair in $\vv{D}$ corresponding to $p$ is that of the vector $\pQ(p) - \pic(p)$. Since $\vv{D}$ moves both $\pic(u)$ and $\pic(v)$ to $O$, we can view it as dilating $\pic(e)$ (as a sub-framework) about $O$ by a factor of $0$. As discussed in the proof of Theorem \ref{trivDesMotCorr}, it follows that $\rho(\vv{D})$ is an infinitesimal motion that rotates $\pic(u)$ and $\pic(v)$ around $O$ with angular velocity $-1$, i.e. a clockwise angular speed of $1$.

    But by definition, any infinitesimal motion must restrict to a trivial infinitesimal motion on the rigid component of $e$ in $(G,\pic)$. Hence, $\rho(\vv{D})$ also rotates $\pic(w)$ around $O$ with the same angular velocity. The parallel design $\vv{D}$ must then move $\pic(w)$ to $O$ as well, meaning $\pQ(w) = O$.
\end{proof}

Alternatively, we can eschew the design-motion correspondence and infinitesimal motions by noting that $\vv{D}$ must restrict to a trivial parallel design on the rigid component of $e$ in $(G,\pic)$. Recalling that trivial parallel designs are combinations of translations and dilations, a trivial parallel design that changes the length of a nonzero-length edge to zero must be the ``collapse," i.e. dilation by a factor of $0$, of the whole framework to a single point. Thus, the rigid component of $e$ in $(G,\pic)$, which includes $w$, must ``collapse" under $\vv{D}$ to a single point, namely $O$.

\begin{remark}
    We strongly suspect that the converse of Lemma \ref{edgeContRigCompLemma} holds as well, so that the vertices forced to coincide with $u$ and $v$ when $e$ is contracted are exactly those in its rigid component, but this is contingent upon the claim that if $w$ is not in the rigid component of $e$, then there must exist an infinitesimal motion $\vv{M}$ of $(G,\pic)$ in which $e$ remains fixed, but $w$ has a non-zero velocity. However, we have not been able to eliminate the possibility that the infinitesimal motions fixing the rigid component of $e$ move the rest of the framework in a way that keeps $w$ fixed, but no path of other fixed vertices exists between $w$ and the rigid component. Indeed, this is known to be possible in $3$ dimensions: for example, in Figure 5 of \cite{chubynsky2007algorithms}, if the double-tetrahedron connecting vertices $1$ and $3$ was replaced by a single edge $e = 13$, then the rigid component of $e$ would contain only itself, but there is no infinitesimal motion of the whole framework that restricts to a non-trivial infinitesimal motion of the subgraph $(\{1,2,3\},e)$.
\end{remark}

Returning to the frameworks on the triangular prism in Figure \ref{fig:PrismNonTrivContr}, we can use this lemma to deduce from $(J,\pQ)$ that vertex $w$ is not in the rigid components of edges $d$, $e$, or $f$ in $(J,\pic)$. Similarly, $(J,\pS)$ demonstrates that the rigid component of edge $a$ in $(J,\pic)$ does not contain any vertex besides its endpoints $u$ and $w$.

Either of these assertions on its own implies that $(J,\pic)$ is infinitesimally flexible, since the rigid component of any (non-zero-length) edge in an infinitesimally rigid framework is necessarily the whole framework. The following geometric proof of Theorem \ref{graphMinFlexThm} formalizes this line of reasoning.

\begin{proof} [Proof 2 (of Theorem \ref{graphMinFlexThm})]
    We begin with the reverse direction. Let $(G,\pic)$ be a non-trivial framework on a graph $G=(V,E)$ with slopes $\mTuple$, and let $T$ be a spanning tree of $G$ such that every edge in $T$ is non-trivially contractible for $\mTuple$. The non-triviality of $(G,\pic)$ implies that there exists an edge $e=uv\in T$ having non-zero length in this framework. Since $e$ is non-trivially contractible for $\mTuple$, there exists a different non-trivial framework $(G,\pQ)$ with slopes $\mTuple$ contracting $e$. Because $(G,\pQ)$ is non-trivial, there exists some $w\in V$ such that $\pQ(w) \neq \pQ(u) = \pQ(v)$. Therefore, by Lemma \ref{edgeContRigCompLemma}, $w$ is not in the rigid component of $e$ in $(G,\pic)$, and the framework must thus be infinitesimally flexible.

    Conversely, suppose that $(G,\pic)$ is infinitesimally flexible, let $\vv{M}$ be a non-trivial infinitesimal motion of the framework, and choose an arbitrary $e=uv \in T$. We will use $\vv{M}$ to construct a non-trivial framework $(G,\pQ)$ that contracts $e$, using the fact that in general, $\vv{M}$ as a vector of displacements changes the length of $e$, and it can therefore be scaled so that it changes this length to $0$.
    
    If $e$ has length $0$ in $(G,\pic)$, then $\pic$ is the desired $\pQ$. We thus assume that $e$ has some horizontal length $L_\pic := x_u - x_v \neq 0$ in $(G,\pic)$. Now, consider the parallel design $\rho^{-1}(\vv{M})$, which must be non-trivial by Theorem \ref{trivDesMotCorr}. As a vector of displacements, it moves $(G,\pic)$ to some other framework $(G,\pQ')$ with the same slopes $\mTuple$, in which $e$ has horizontal length $L_{\pQ'}$ (noting that $L_{\pQ'}$ may have a different sign from $L_\pic$). If $L_{\pQ'} = 0$, then either $(G,\pQ')$ is trivial, which implies that $\rho^{-1}(\vv{M})$ is a dilation and contradicts the non-triviality assumption, or $(G,\pQ')$ is a non-trivial framework contracting $e$ and we are done, with $\pQ := \pQ'$. Hence, we assume $L_{\pQ'} \neq 0$ as well. Finally, if $L_{\pQ'} = L_\pic$, then we can add a dilation to $\rho^{-1}(\vv{M})$, and correspondingly a rotation to $\vv{M}$, so that $L_{\pQ'} \neq L_\pic$.

    We thus have $L_{\pic}, L_{\pQ'} \neq 0$ and $L_{\pic} \neq L_{\pQ'}$. Scaling $\vv{M}$ by a factor of $L_\pic/(L_\pic - L_{\pQ'})$ yields a new non-trivial design-motion pair, where the new parallel design $(L_\pic/(L_\pic - L_{\pQ'}))\cdot\rho^{-1}(\vv{M})$ moves $(G,\pic)$ to a framework $(G,\pQ)$ in which $e$ has length $0$. This framework cannot be trivial because if it were, then $\rho^{-1}(\vv{M})$ would be a dilation, contradicting the non-triviality assumption for $\vv{M}$ again. Therefore, $(G,\pQ)$ shows that an arbitrary $e \in T$ is non-trivially contractible for $\mTuple$.
\end{proof}

\subsection{Revisiting the Triangular Prism's Flexibility Variety} \label{prismReturnSec}

Having established what edge contractions indicate about infinitesimal motions and rigid components of a framework, we return to the flexibility variety of the triangular prism graph.

Recall from Example \ref{prismComputeEx} that the subset $V_3$ of $\Ff(J)$ is the vanishing locus $V(\langle p_1,p_2,p_3\rangle)\subset \Rr^9$ of the following circuit polynomials:
\begin{align*}
    p_1 =\ &\tau(J/\{d,e,f\}\cong K_4) \\
    p_2 =\ &\tau(J/\{g,h,i\}\cong K_4) \\
    p_3 =\ &\tau(J/a \cong W_4) 
\end{align*}

Since the tree polynomial of a graph vanishes at $\mTuple\in\Rr^r$ if and only if there exists a non-trivial framework on the graph with slopes $\mTuple$, the vanishing of $p_1(\mTuple)$ (resp. $p_2(\mTuple)$, $p_3(\mTuple)$) is equivalent to the existence of a non-trivial framework on $J$ with slopes $\mTuple$ that simultaneously contracts the edges $\{d,e,f\}$ (resp. $\{g,h,i\}$, $\{a\}$).

\begin{remark} \label{bAndcRmk}
    The edge $a$ is not combinatorially distinct from $b$ or $c$. Just as the defining ideal of $V_1$ is given as $\langle h - i, g - i \rangle$ rather than $\langle h - i, g - h \rangle$, the appearance of $J/a$ rather than $J/b$ or $J/c$ in $p_3$ is an artifact of an automated choice of generators by Macaulay2. Indeed, we have $\tau(J/b) = (f-d)p_1 + (g-i)p_2 - p_3$ and $\tau(J/c) = (f-e)p_1 + (h-i)p_2 - p_3$.
\end{remark}

\begin{figure}[H]
    \centering
    \includegraphics[width=0.7\linewidth]{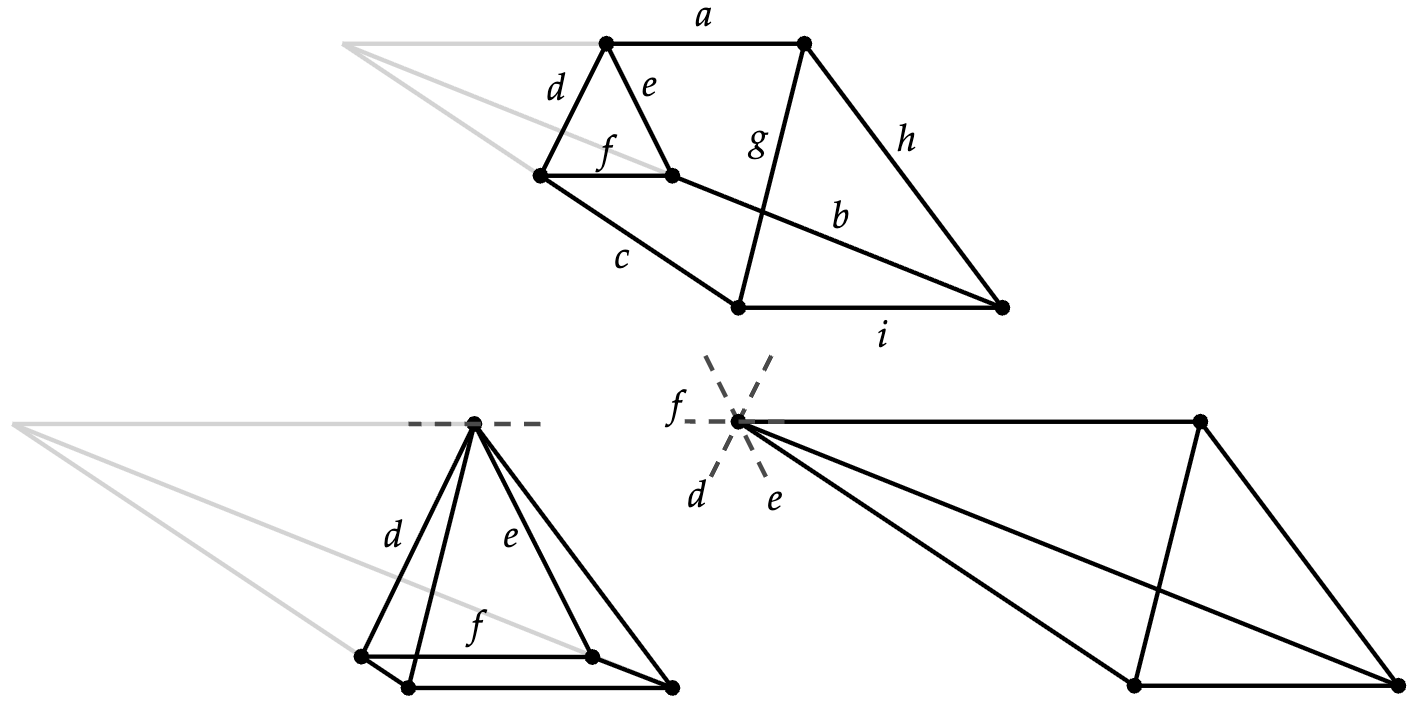}
    \captionsetup{width=0.8\textwidth}
    \caption{A family of infinitesimally flexible frameworks on the triangular prism graph $J$, in which triangle $def$ ``slides along" edges $a$, $b$, and $c$.}
    \label{fig:PrismSlide}
\end{figure}

Let us assume temporarily that every edge in a framework $(J,\pic)$ has non-zero length. Then these three conditions all describe the same case, in which the triangles $def$ and $ghi$ can ``slide" along the edges $a$, $b$, and $c$ while maintaining their slopes, as shown in Figure \ref{fig:PrismSlide}.

If the triangles can be shifted in this way, then either triangle can be contracted, as $def$ is in the right framework, or the triangles can be moved so that a connected pair of their vertices meet, allowing $a$ to non-trivially contract in the middle framework. Note that this condition is also equivalent to $a$, $b$, and $c$ being concurrent, where we consider parallel lines to be concurrent at infinity so that the framework contracting a triangle looks like $(J,\pQ)$ in Figure \ref{fig:PrismNonTrivContr}.

The vanishing of the three polynomials $p_1$, $p_2$, and $p_3$ thus seems redundant, but the differences between them become apparent when we remove the assumption that all edges have non-zero length. For example, in the framework at the bottom right of Figure \ref{fig:PrismSlide}, if $f$ had a different slope than it does, creating a different slope tuple $\mTuple'$, then the triangle $def$ would not be able to ``slide" away from the intersection point of $a$, $b$, and $c$. Consequently, contracting triangle $ghi$ would necessarily create a trivial framework, meaning $p_2(\mTuple')$ might not vanish even though $p_1(\mTuple')$ does. Similarly, in the bottom left framework of Figure \ref{fig:PrismSlide}, changing the slope of $a$ would prevent the edge from having any non-zero length, and $p_3$ would vanish while $p_1$ and $p_2$ would not.

To understand what these polynomials tell us about the infinitesimal motions of a framework on $J$, we apply the connection between rigid components and single edge contractions given by Lemma \ref{edgeContRigCompLemma} to the more general case of multiple edge contractions:

\begin{proposition} \label{motionFixingFProp}
    Let $(G,\pic)$ be a non-trivial framework on a graph $G = (V,E)$ with slopes $\mTuple$, and let $F\subseteq E$ be a connected set of edges that do not all have zero length in $(G,\pic)$. Then there exists a non-trivial framework on $G/F$ with slopes $\mTuple \setminus F$ if and only if there exists a non-zero infinitesimal motion of $(G,\pic)$ that fixes $(F,\pic\eval_F)$, i.e. assigns zero velocities to all vertices spanned by $F$.
\end{proposition}

\begin{proof}
    Let $(G/F,\pQ')$ be a non-trivial framework with slopes $\mTuple \setminus F$. Adding the edges in $F$ to this framework with zero length and slopes agreeing with $\mTuple$, as in Remark \ref{edgeContEquivalenceRmk}, yields a non-trivial framework $(G,\pQ)$ with slopes $\mTuple$ that simultaneously contracts all edges in $F$. Let $\vv{D} \in \Rr^{2n}$ be the vector of displacements moving $(G,\pic)$ to $(G,\pQ)$. In other words, $\vv{D}$ is a parallel design of $(G,\pic)$ that restricts to a dilation by a factor of $0$ on $(F,\pic\eval_F)$, but not on all of $(G,\pic)$ because $(G,\pQ)$ is non-trivial. Let $O$ be the point $\pQ(u) = \pQ(v)$ for all $f=uv\in F$. Then $\vv{M} := \rho(\vv{D})$ is an infinitesimal motion of $(G,\pic)$ that rotates $(F,\pic\eval_F)$ around $O$ with angular velocity $1$, as in the proof of Theorem \ref{trivDesMotCorr}, but does not do so for all of $(G,\pic)$ because the displacements $\vv{D}$ do not move all vertices to $O$. Finally, we add to $\vv{M}$ a rotation around $O$ with angular velocity $-1$ to get an infinitesimal motion $\vv{M'}$ that fixes $(F,\pic\eval_F)$, but must assign a non-zero velocity to some vertex outside of $F$ because $\vv{M}$ did not rotate all of $(G,\pic)$ around $O$.

    Each of these steps can be reversed to prove the opposite direction. Given an infinitesimal motion $\vv{M'} \neq \mathbf{0}$ that fixes $(F,\pic\eval_F)$, we can add some rotation with angular velocity $1$ to it, then apply $\rho^{-1}$ and treat the resulting parallel design as a vector of displacements to construct a non-trivial framework $(G,\pQ)$ that contracts all edges in $F$. Finally, removing $F$ from $(G,\pQ)$ yields a non-trivial framework on $G/F$ with slopes $\mTuple\setminus F$.
\end{proof}
    
If $G/F$ is a graph with $r = 2n-2$, then the conditions in Proposition \ref{motionFixingFProp} are also equivalent to $\tau(G/F)$ vanishing. In the example at hand, then, the polynomial $p_1$ vanishes at the slope tuple $\mTuple \in \Rr^9$ of a framework $(J,\pic)$ if and only if either $(1)$ edges $d$, $e$, and $f$ are all contracted in $(J,\pic)$, or $(2)$ there exists a non-zero infinitesimal motion on $(J,\pic)$ fixing all three. The other two polynomials can be described in the analogous ways with their respective sets of contracted edges.

Note that $(J,\pic)$ being non-trivial means that condition $(1)$ does not apply to all three edge sets $\{d,e,f\}$, $\{g,h,i\}$, and $\{a\}$, precisely because these edges span the whole graph $J$. Hence, all three polynomials $p_i$ vanish for a non-trivial framework $(J,\pic)$ if and only if there exists a non-zero infinitesimal motion of $(J,\pic)$ fixing one of the three edge sets. Moreover, if $(J,\pic)$ has no edges of length zero, meaning condition $(1)$ does not apply to \textit{any} of the vertex sets, then the vanishing of the polynomials is equivalent to the existence of non-zero infinitesimal motions that fix each of the three edge sets.

Our work with rigid components, along with the specific tree polynomials that define $V_3$, thus provides additional information about the structure of flexible frameworks on $J$:

\begin{remark}
    In an infinitesimally flexible framework on $J$ with no degenerate triangles or zero-length edges, the edge sets $\{d,e,f\}$, $\{g,h,i\}$, and $\{a\}$ each have non-trivial infinitesimal motions that hold them fixed. By the symmetry noted in Remark \ref{bAndcRmk}, edges $b$ and $c$ likewise admit non-trivial infinitesimal motions holding them fixed.
\end{remark}

Recall that the algebraic explanation for the connection between edge contractions and infinitesimal flexibility, given in Section \ref{graphMinsAlgSec}, relied on a spanning tree matrix and hence a choice of a spanning tree. On the other hand, the interpretation through parallel designs and rigid components in Section \ref{graphMinsGeoSec} requires no such choice. The geometric view thus allows for a spanning-tree-free reformulation of Theorem \ref{graphMinFlexThm}:

\begin{theorem} \label{lastThm}
    Let $G = (V,E)$ be a graph with $r = 2n - 3$. A framework $(G,\pic)$ with slopes $\mTuple$ is infinitesimally flexible if and only if some edge $e\in E$ with non-zero length in $(G,\pic)$ contracts non-trivially for $\mTuple$.
\end{theorem}

This result elucidates the connection between edge contractions and an earlier characterization of infinitesimally flexible frameworks. In Theorem \ref{flexRedrawingThm}, the parallel design moving $(G,\pic)$ to $(G,\pQ)$ as a vector of displacements can be scaled, as in Proof 2 of Theorem \ref{graphMinFlexThm}, to construct a new framework that contracts any chosen non-zero-length edge, and conversely, any non-trivial framework contracting an edge of non-zero length in $(G,\pic)$ is a suitable $(G,\pQ)$.

\section*{Acknowledgments}

I thank Jessica Sidman, who advised the undergraduate thesis upon which this article is based, for her extensive constructive feedback throughout the writing process. I am also grateful to Jeremy Martin, whose work in \cite{martin2003geometry} was a primary influence, and to Louis Theran for personal communication that inspired the formulation of the slope rigidity matrix (Definition \ref{SRDef}), strengthening the conceptual bridge between infinitesimal rigidity and Martin's spanning tree matrices. Finally, I thank Jeremy Martin and Zvi Rosen for their helpful comments on an earlier draft.

This work was supported by the Amherst College Post-Baccalaureate Research Fellowship.

\bibliographystyle{abbrv}
\bibliography{refs}
% \nocite{*}

\end{document}